\documentclass[oneside,11pt]{amsart}

\usepackage{amssymb,amsfonts,amsmath,amsthm}
\usepackage{amscd}
\usepackage{tikz-cd}
\usepackage{mathtools}
\usepackage{lmodern}
\usepackage{microtype}
\usepackage{booktabs,array}
\usepackage[all,arc]{xy}
\usepackage{enumerate}
\usepackage{mathrsfs}
\usepackage[toc,page]{appendix}
\usepackage[left=3cm, right=3cm, bottom=3cm]{geometry}
\usepackage{graphicx}
\usepackage{tabularx}
\usepackage{url}
\usepackage{color}
\usepackage{float}
\usepackage{comment}
\usepackage[colorlinks]{hyperref}
\hypersetup{
bookmarksnumbered,
pdfstartview={FitH},
breaklinks=true,
linkcolor=blue,
urlcolor=blue,
citecolor=blue,
bookmarksdepth=2
}
\usepackage[nameinlink,capitalise,noabbrev]{cleveref}

\allowdisplaybreaks

\newtheorem{thm}{Theorem}[section]
\newtheorem*{thm*}{Theorem}
\newtheorem*{cor*}{Corollary}
\newtheorem*{prop*}{Proposition}

\newtheorem{prop}[thm]{Proposition}
\newtheorem{lem}[thm]{Lemma}

\theoremstyle{definition}

\theoremstyle{remark}
\newtheorem{rem}[thm]{Remark}

\makeatletter
\let\origsection\section
\renewcommand\section{\@ifstar{\starsection}{\nostarsection}}

\newcommand\nostarsection[1]
{\sectionprelude\origsection{#1}\sectionpostlude}

\newcommand\starsection[1]
{\sectionprelude\origsection*{#1}\sectionpostlude}

\newcommand\sectionprelude{%
  \vspace{1em}
}

\newcommand\sectionpostlude{%
  \vspace{1em}
}

\makeatother

\makeatletter
\let\c@equation\c@thm
\makeatother
\numberwithin{thm}{section}
\numberwithin{equation}{section}

\crefname{thm}{theorem}{theorems}
\Crefname{thm}{Theorem}{Theorems}
\crefname{prop}{proposition}{propositions}
\Crefname{prop}{Proposition}{Propositions}
\crefname{lem}{lemma}{lemmas}
\Crefname{lem}{Lemma}{Lemmas}
\crefname{cor}{corollary}{corollaries}
\Crefname{cor}{Corollary}{Corollaries}
\crefname{defn}{definition}{definitions}
\Crefname{defn}{Definition}{Definitions}
\crefname{rem}{remark}{remarks}
\Crefname{rem}{Remark}{Remarks}

\title[Geometric $P=W$ for rank two character varieties]
{The Geometric $P=W$ Conjecture for Rank Two Character Varieties}
\author{Pengfei Huang}
\address{School of Mathematics, Nanjing University, Nanjing 210093, China}
\email{pfhwangmath@gmail.com}
\author{Tao Su}
\address{Beijing Institute of Mathematical Sciences and Applications, Beijing, China}
\email{sutao@bimsa.cn}

\begin{document}
\pagenumbering{arabic}

\begin{abstract}
Let $X$ be a compact Riemann surface of genus $g\geq 2$ and let $G$ be either $\mathrm{SL}_2(\mathbb{C})$ or $\mathrm{GL}_2(\mathbb{C})$. We prove the geometric $P=W$ conjecture for the ordinary character variety $M_{\mathrm{B}}(X,G)$. More precisely, we construct a homotopy equivalence from the sphere of the Hitchin base to the dual boundary complex under which the radial Hitchin map agrees, up to homotopy, with Betti boundary evaluation after applying the nonabelian Hodge correspondence. In the special linear case we use the multicurve compactification and the limiting quadratic differential on the Morgan--Shalen boundary, while in the general linear case we also use the logarithmic absolute values of the determinant character, which recover the trace of the Higgs field through the real period isomorphism. For a fixed boundary evaluation, a Hitchin section determines the comparison map up to homotopy.
\end{abstract}

\maketitle

\section{Introduction}\label{sec:introduction}

Let $X$ be a compact Riemann surface of genus $g$ with canonical bundle $K_X$, and let $G$ be either $\mathrm{SL}_2(\mathbb{C})$ or $\mathrm{GL}_2(\mathbb{C})$. The \emph{Betti moduli space} $M_{\mathrm{B}}(X,G)=\mathrm{Hom}(\pi_1(X),G)/\!\!/G$ is the ordinary character variety, whose points correspond to semisimple representations of $\pi_1(X)$ up to conjugation. On the Dolbeault side, $M_{\mathrm{Dol}}(X,G)$ parametrizes polystable Higgs bundles of rank two and degree zero, with trivial determinant and trace-free Higgs field in the special linear case. The nonabelian Hodge correspondence gives a homeomorphism $\Psi:M_{\mathrm{Dol}}(X,G)\to M_{\mathrm{B}}(X,G)$ \cite{Hit87,Don87,Cor88,Sim92,Sim94a,Sim94b}. Throughout this paper the surface has no punctures and the character variety has no central twist, so that reducible characters are included.

The cohomological $P=W$ conjecture compares the perverse Leray filtration $P$ of the Hitchin map with the weight filtration $W$ of the mixed Hodge structure on the Betti side. In the smooth twisted case, let $H^m_{\mathrm{Dol}}$ and $H^m_{\mathrm{B}}$ denote the rational cohomology of the Dolbeault and Betti moduli spaces, respectively. For the nonabelian Hodge homeomorphism $\Psi_{\mathrm{tw}}$ between these spaces, the assertion is $P_k H^m_{\mathrm{Dol}}=\Psi_{\mathrm{tw}}^*W_{2k}H^m_{\mathrm{B}}=\Psi_{\mathrm{tw}}^*W_{2k+1}H^m_{\mathrm{B}}$ with the usual perverse indexing. De Cataldo, Hausel and Migliorini proved this equality for Higgs bundles of rank two and odd degree \cite{dCHM12}, and for $\mathrm{GL}_n$ in coprime rank and degree there are proofs by Maulik and Shen, Hausel, Mellit, Minets and Schiffmann, and Maulik, Shen and Yin \cite{MS24,HMMS26,MSY25}. For the singular ordinary character varieties in genus two and rank two, Felisetti and Mauri proved the corresponding assertions for both ordinary and intersection cohomology \cite{FM22}.

For punctured curves, the cohomological $P=W$ conjecture also involves the choice of local monodromy data. In the parahoric formulation of the tame nonabelian Hodge correspondence developed by the first author and his coauthors for connected complex reductive groups \cite{HKSZ25}, the Betti objects are the so called filtered $G$-local systems, and for $G=\mathrm{GL}_n$ one recovers the ordinary character variety of the punctured curve when all Betti weights are zero \cite[Example~3.25]{HS25}. When the local monodromies are required to lie in the closures of prescribed conjugacy classes whose semisimple parts form an intrinsically generic tuple, the second author proves the cohomological $P=W$ conjecture in rational intersection cohomology for every nonempty relative character variety of a connected complex reductive group, and in ordinary rational cohomology when the variety is rationally smooth \cite[Theorem~A and Corollary~B]{SuPW26}. For compact curves without punctures, Fu has announced the analogous intersection-cohomological comparison for untwisted character varieties, for all such groups and every flat topological type \cite[Theorem~1.1]{Fu26}.

The geometric $P=W$ conjecture concerns the behavior of $\Psi$ near infinity. A Higgs bundle outside a compact set determines a direction in the Hitchin base, while on the Betti side a representation near the boundary determines a point of the complex recording how the boundary components meet. Katzarkov, Noll, Pandit and Simpson conjectured that there is a homotopy equivalence between the two targets for which these maps form a homotopy commutative square with $\Psi$ \cite[Conjecture~1.1]{KNPS15}. Simpson recalled this square in \cite[Conjecture~11.1]{Sim16}. For ordinary character varieties the open Betti space itself can be singular, and Mauri, Mazzon and Stevenson formulated the same comparison using a divisorial log terminal compactification which retains the whole open variety \cite[Section~4.2 and Conjecture~4.2.7]{MMS22}. The relation between this square and the highest weight part of cohomological $P=W$ is established in \cite[Theorem~6.2.6]{MMS22} under their additional Assumption~6.2.5.

On the Dolbeault side, the Hitchin map $h_G$ assigns to a Higgs field $\varphi$ its characteristic coefficients \cite{Hit87,Nit91}. We identify its base $\mathcal{A}_G$ with $H^0(X,K_X^{\otimes 2})$ for the special linear group and with $H^0(X,K_X^{\otimes 2})\oplus H^0(X,K_X)$ for the general linear group, using the order $(\mathrm{det}\,\varphi,\mathrm{tr}\,\varphi)$ in the latter case. Then, for a fixed Hermitian norm on $\mathcal{A}_G$ with the indicated summands orthogonal, the \emph{radial Hitchin map} is the map $\chi=h_G/\|h_G\|$ to the unit sphere $S(\mathcal{A}_G)$, which is defined outside a compact set by properness of $h_G$ \cite{Nit91}.

On the Betti side, let $(Y,D)$ be a projective divisorial log terminal (dlt) compactification with $Y\setminus D=M_{\mathrm{B}}(X,G)$. We take $D$ to be reduced and require that all nonempty intersections of its irreducible components be irreducible, which can be achieved by a suitable modification \cite[Lemmas~4.3.1 and~4.3.3]{MMS22}. The \emph{dual boundary complex} $\Delta(D)$ is then the geometric realization of the simplicial complex with one vertex for each component and one simplex for each nonempty intersection. We denote by $\mathrm{ev}$ the \emph{boundary evaluation map} from a neighborhood of infinity to $\Delta(D)$, which is defined by a full partition of unity and whose construction we recall in Section~\ref{sec:boundary}. All comparisons of end maps below mean ordinary homotopies after restricting to a sufficiently small common neighborhood of infinity.

In rank one the two directions can be seen explicitly. For a character $\lambda$ corresponding to a Higgs line bundle with Higgs field $\phi$, the values of $\log|\lambda|$ on a homology basis are the periods of $\phi+\overline{\phi}$ up to a common sign fixed by the convention for holonomy. Their signs and relative sizes describe the approach to the coordinate divisors of $(\mathbb{P}^1)^{2g}$, and the real period isomorphism identifies the two directions after radial normalization \cite[Section~4.4]{MMS22} \cite[Section~7.4]{GX08}. In rank two the logarithms of the absolute values of the determinant character recover the trace of the Higgs field, leaving the direction of its trace-free part to be determined.

On a punctured sphere, Simpson calculated the boundary homotopy type for rank two and generic conjugacy classes \cite[Theorem~1.1]{Sim16}.
For a class of wild character varieties on $\mathbb{P}^1$ with one irregular singularity, the second author proved that the dual boundary complex is homotopy equivalent to a sphere \cite[Theorem~4.7]{Su25}. 
Szab\'o proved the geometric comparison in the Painlev\'e cases \cite[Theorem~2]{Sza21}, for which N\'emethi and Szab\'o gave a proof using plumbing calculus \cite{NS22}, and Eper and Szab\'o established the comparison in the rank three $\widetilde{E}_6$ case \cite[Theorem~1.1]{ES26}. For punctured curves of arbitrary genus, the second author proved that the dual boundary complex of a nonempty very generic $\mathrm{GL}_n$-character variety with fixed semisimple local conjugacy classes is homotopy equivalent to a sphere \cite[Theorem~3.10]{Su26}.

For punctured curves and connected complex reductive groups, the second author constructs projective log canonical compactifications $(Y,D)$ with $K_Y+D\sim0$ for each irreducible component of the normalized relative character variety with prescribed conjugacy-class closures and compatible, intrinsically generic semisimple data \cite[Theorem~A]{SuLCY26}. When only these semisimple parts are prescribed up to conjugacy, each connected component of the resulting character variety admits such a compactification with a projective $\mathbb{Q}$-factorial dlt modification that is an isomorphism over that component \cite[Theorem~C]{SuLCY26}.

For compact curves, Mauri, Mazzon and Stevenson proved the geometric conjecture in rank one for every genus and for the general and special linear groups in every rank on an elliptic curve \cite[Theorems~4.4.1 and~5.4.1]{MMS22}. For smooth projective varieties with nilpotent fundamental group, a related result compares the dual boundary complex of the normalized Betti component containing the trivial representation with the Weyl group quotient of the torus spectral data base minus the origin \cite[Theorem~C]{BFGKNU26}. The nilpotence hypothesis holds for elliptic curves but fails for compact curves of genus at least two.

For a closed curve of genus at least two and either of the two groups considered here, the dual complex was already known to be simply connected and to have the rational homology of a sphere \cite[Corollary~7.0.2 and Theorem~7.0.3]{MMS22}, with the correction in \cite{MMS23}. These results do not exclude torsion in integral homology, and even a homotopy equivalence between the two targets need not identify the two maps into them. The goal of this paper is to establish this comparison for ordinary rank two character varieties of compact Riemann surfaces of genus at least two. Fix a compactification $(Y,D)$ and a boundary evaluation $\mathrm{ev}$ as above; our main result is the following.

\begin{thm}\label{thm:main}
If $g\geq2$, there are neighborhoods of infinity $U_{\mathrm{Dol}}$ and $U_{\mathrm{B}}$ and a map $a_G$ such that the diagram
$$
\begin{CD}
 U_{\mathrm{Dol}} @>{\Psi}>> U_{\mathrm{B}}\\
 @V{\chi}VV                    @VV{\mathrm{ev}}V\\
 S(\mathcal{A}_G) @>{a_G}>> \Delta(D)
\end{CD}
$$
is homotopy commutative and both horizontal arrows are homotopy equivalences. For the given evaluation, $a_G$ is unique up to homotopy.
\end{thm}

By Riemann--Roch the sphere $S(\mathcal{A}_G)$ has dimension $6g-7$ for $\mathrm{SL}_2(\mathbb{C})$ and $8g-7$ for $\mathrm{GL}_2(\mathbb{C})$. The theorem identifies the homotopy class of the Betti evaluation with the Hitchin direction. A separate conjecture asks for a dlt log Calabi--Yau compactification whose dual complex is piecewise linearly homeomorphic to a sphere \cite[Conjecture~1.3.1]{MMS22}.

We first determine the homotopy type of the dual boundary complex. Ayilliath-Kutteri, Farajzadeh-Tehrani and Frohman constructed a projective compactification of the special linear character variety whose boundary is described by a polyhedral decomposition of a sphere \cite[Theorem~1.5]{AFT25}. Although this compactification need not be dlt, the authors observe that one can obtain a dlt model by toric blowups for which the boundary polytope complex remains a sphere \cite[Remark~1.6]{AFT25}. Arg\"uz and Bousseau prove that the pair is log canonical and that the special linear character variety admits a dlt log Calabi--Yau compactification \cite[Theorems~A and~B]{AB26}. Since the finite collection of trace functions used in Section~\ref{sec:angles} is chosen by approximation, we use their result for the original pair together with Burke's comparison for closed inverse images \cite[Theorem~B]{Bur26} to compute the homotopy type on a dlt model where these functions extend to morphisms to $\mathbb{P}^1$. For the general linear group we shall take account of the finite group which acts simultaneously on the determinant-one character variety and on the square root of the determinant, and we shall compare the intersections of the images of the boundary components in the quotient.

For the analytic comparison, Daskalopoulos, Dostoglou and Wentworth identify the limiting direction of the quadratic differential on the entire Morgan--Shalen boundary of the special linear character variety, including limits with abelian length function \cite{DDW00}. In Section~\ref{sec:angles} we approximate this direction by finitely many normalized log traces, which on the chosen model can be recovered up to a vanishing error from the pole orders of the corresponding regular functions. In the general linear case the determinant character can become unbounded while the determinant-one part remains in a compact set, which requires a joint boundary that records the relative growth of the log traces and the logarithmic absolute values of the determinant. An example with reducible characters shows that the original radial map need not extend to this boundary, whereas the homotopic representative that we construct yields a map $\beta:\Delta(D)\to S(\mathcal{A}_G)$, to which a Hitchin section gives a right inverse up to homotopy. Since both spaces have the homotopy type of spheres of the same dimension, this determines the degree of $\beta$ up to sign and finishes the proof.

\section{The dual boundary complexes}\label{sec:boundary}

Throughout this section and the next we assume that $g\geq 2$. In order to compare the Hitchin direction with the boundary evaluation, we will need a compactification of $M_{\mathrm{B}}(X,G)$ on which a prescribed collection of regular functions extends to morphisms to $\mathbb{P}^1$. We first explain how to compare the evaluation maps when the compactification is changed.

A normal variety is \emph{of klt type} if it admits an effective rational boundary with which it forms a Kawamata log terminal pair. For a reduced variety $V$ with irreducible components $V_i$, let $V_I=(\bigcap_{i\in I}V_i)_{\mathrm{red}}$. The \emph{nerve} $N(V)$ of the components has a face $I$ precisely when $V_I$ is nonempty. We denote by $\mathcal{D}(V)$ the generalized dual complex of Burke \cite[Definition~6.1]{Bur26}.

When $V$ is embedded as a boundary in a projective compactification, component neighborhoods $U_i$ with nerve $N(V)$ and a partition of unity subordinate to $\{U_i\setminus V\}$ define the boundary evaluation $\mathrm{ev}_V:(\bigcup_i U_i)\setminus V\to |N(V)|$ to the geometric realization of the nerve, with barycentric coordinates given by the partition. For a dlt compactification $(Y,D)$ as in the introduction, we choose these neighborhoods to be semialgebraic and the partition to be full in the sense of \cite[Assumptions~4.2.5 and~4.2.6, Lemma~4.3.4]{MMS22}, which means that every relative simplex interior is covered on the corresponding intersection of neighborhoods. For the intermediate boundaries in the following lemma we use the same construction with ordinary subordinate partitions, for which fullness is not required.

Let $f:Y\to Z$ be a projective birational morphism between connected projective varieties of klt type, and let $D\subset Z$ be a reduced closed subvariety and $E=(f^{-1}D)_{\mathrm{red}}$. Suppose that $f$ is an isomorphism off these boundaries and that the nonempty intersections $D_I$ and $E_I$ are connected and of klt type.

\begin{lem}\label[lem]{lem:boundary-comparison}
The restriction $f|_E$ induces a homotopy equivalence $F:|N(E)|\to |N(D)|$ for which $F\circ\mathrm{ev}_E\simeq\mathrm{ev}_D\circ f$ on a neighborhood of infinity.
\end{lem}

\begin{proof}
We first identify $\mathcal{D}(V)$ with $|N(V)|$ whenever all nonempty $V_I$ are connected and of klt type. For a union of two reduced closed subvarieties, the square formed by their scheme-theoretic intersection, the two subvarieties and their union is an abstract blowup square. The functor $\mathcal{D}$ sends this square to a homotopy pushout and is unchanged by reduction \cite[Theorem~1.3, Section~6 and proof of Lemma~7.2]{Bur26}. By induction on the number of components, $\mathcal{D}(V)$ is the homotopy colimit of the $\mathcal{D}(V_I)$ over the nonempty faces, with arrows given by reverse inclusion. Every term maps by a homotopy equivalence to a point \cite[Corollary~C]{Bur26}, and the homotopy colimit of the point diagram is the barycentric subdivision of $N(V)$.

For each component $E_i$ let $J_i=\{j:f(E_i)\subset D_j\}$, which is nonempty since $E_i$ is irreducible. If $I$ is a face of $N(E)$, then $f(E_I)\subset D_{J(I)}$, where $J(I)=\bigcup_{i\in I}J_i$. Thus $I\mapsto J(I)$ defines a map $F$ on the barycentric subdivisions. The restrictions $E_I\to D_{J(I)}$ commute with the inclusions of intersections, and passing from each of their generalized dual complexes to a point respects these restrictions. It follows that under the preceding identifications $F$ represents the map $\mathcal{D}(E)\to\mathcal{D}(D)$ induced by $f|_E$. The general fiber of $f$ is a point, so Burke's theorem applied to $D\subset Z$ shows that this map is a homotopy equivalence \cite[Theorem~B, Definition~7.1 and Theorem~7.3]{Bur26}.

Let $U_j$ be neighborhoods of the $D_j$ with nerve $N(D)$. For each $E_i$ choose a neighborhood contained in $\bigcap_{j\in J_i}f^{-1}(U_j)$, and shrink these neighborhoods to have nerve $N(E)$, which is possible by compactness. If $\mathrm{ev}_E(y)$ has support $I$, then $F(\mathrm{ev}_E(y))$ has support contained in $J(I)$ and $f(y)$ belongs to $U_j$ for all $j\in J(I)$. Since $f(y)$ also belongs to each $U_j$ in the support of $\mathrm{ev}_D(f(y))$, the two values lie in a common simplex. Linear interpolation gives the required homotopy. For any other choice of neighborhoods one takes a common refinement by shrinking the component neighborhoods and applies the same argument on the smaller end.
\end{proof}

If $(Y,E)$ is a projective reduced dlt pair and every nonempty $E_I$ is irreducible, then $|N(E)|$ is its dual complex $\Delta(E)$ \cite[Assumption~4.2.4]{MMS22}. Each such $E_I$ is a normal stratum with a dlt boundary by adjunction \cite[Theorem~4.16 and Section~4.2]{Kol13}, and a quasi-projective dlt pair admits a perturbation to a klt pair \cite[Proposition~2.43]{KM98}. Hence $Y$ and the nonempty $E_I$ are of klt type, even when the individual components of $E$ are not $\mathbb{Q}$-Cartier.

Now fix regular functions $f_1,\ldots,f_m$ on $M_{\mathrm{B}}(X,G)$. In the following proposition we take the boundary to be reduced and require that all nonempty intersections of its irreducible components be irreducible.

\begin{prop}\label[prop]{prop:boundary}
There is a projective $\mathbb{Q}$-factorial dlt compactification of $M_{\mathrm{B}}(X,G)$ on which the $f_j$ extend to morphisms to $\mathbb{P}^1$. Its dual complex is homotopy equivalent to $S^{6g-7}$ in the special linear case and to $S^{8g-7}$ in the general linear case.
\end{prop}

\begin{proof}
First suppose $G=\mathrm{SL}_2(\mathbb{C})$. Choose a pants decomposition with an embedded dual graph as in \cite[Theorem~B(i)]{AB26}, and let $(Z,D)$ be the resulting normal projective compactification defined by the multicurve filtration of Ayilliath-Kutteri, Farajzadeh-Tehrani and Frohman \cite[Theorems~1.4, 1.5 and~4.2]{AFT25}. Its reduced boundary is the projective spectrum of a toric face ring, and the slice of its fan in degree one is a polyhedral sphere of dimension $6g-7$. For a maximal cone $\sigma$ the corresponding component has homogeneous coordinate ring $\mathbb{C}[Q_\sigma]$, where the monoid $Q_\sigma$ of multicurve coordinates is saturated in the group it generates \cite[Definition~4.4 and proof of Theorem~1.5]{AFT25}.

The ideal of each component is spanned by the monomials outside its cone. Therefore, if a collection of maximal cones intersects in $\tau$, their component ideals together kill precisely the monomials outside $\tau$. The intersection of the components is empty for $\tau=\{0\}$, and otherwise it is $\mathrm{Proj}\,\mathbb{C}[Q_\sigma\cap\tau]$ for any maximal cone $\sigma$ in the collection. The face monoid is saturated in its own group, so this is a connected normal projective toric variety. It follows also that $N(D)$ is the nerve of the maximal closed polytopes in the slice. In a common triangulation these polytopes are subcomplexes with contractible nonempty intersections, and their nerve is therefore homotopy equivalent to their union \cite[Section~4.G]{Hat02}. In particular, $|N(D)|\simeq S^{6g-7}$.

We check the singularities required in \Cref{lem:boundary-comparison}. If $(W,B)$ is log canonical, $W\setminus B$ is klt, and there is an effective $\mathbb{Q}$-Cartier divisor $H$ with $\mathrm{Supp}(H)=\mathrm{Supp}(B)$, then $(W,B-\epsilon H)$ is klt for sufficiently small positive rational $\epsilon$. Indeed $B-\epsilon H$ is effective and $K_W+B-\epsilon H$ is $\mathbb{Q}$-Cartier, and subtracting $\epsilon H$ strictly increases the log discrepancy of every divisorial valuation centered in $B$. The remaining valuations have center meeting the klt open set. This applies to $(Z,D)$ by \cite[Theorem~B(i) and Proposition~2.15(v)]{AB26} and \cite[proof of Corollary~4.3.2]{MMS22}. It also applies to each normal projective toric intersection with its toric boundary: the latter pair is log canonical, and translating the polytope of an ample toric Cartier divisor by a rational interior point gives a $\mathbb{Q}$-Cartier divisor with positive coefficient on every toric boundary component \cite[Chapters~6 and~11]{CLS11}.

For $G=\mathrm{GL}_2(\mathbb{C})$, let $T=\mathrm{Hom}(H_1(X,\mathbb{Z}),\mathbb{C}^*)$ and $\Gamma=H^1(X,\{\pm1\})$. Choosing a square root $\eta$ of the determinant of a representation $\rho$ gives a pair $(\eta^{-1}\rho,\eta)$ consisting of a determinant-one representation and a character. This identifies the pullback along the squaring map of $T$ before taking the conjugation quotient, and the deck action commutes with conjugation. Thus $M_{\mathrm{B}}(X,G)$ is the quotient of $M_{\mathrm{B}}(X,\mathrm{SL}_2(\mathbb{C}))\times T$ by $\Gamma$, acting by $(\sigma,\eta)\mapsto(\alpha\sigma,\alpha\eta)$ for $\alpha\in\Gamma$ \cite[Section~2.2, before Lemma~2.3]{BS23}.

Twisting by $\alpha$ acts diagonally on the multicurve basis, since it multiplies the trace function of each curve by the sign of $\alpha$ on that curve \cite[Sections~2 and~4]{AFT25}. It preserves the filtration defining $Z$ and the monomial ideal of each component of $D$. Using a homology basis to compactify $T$ by $(\mathbb{P}^1)^{2g}$, we see that multiplication by a sign preserves both zero and infinity in each coordinate. Thus every component $B_i$ of the product boundary is preserved individually.

Let $q$ denote the finite quotient of this product compactification. Since its fibers are $\Gamma$-orbits, $q^{-1}(q(B_i))=B_i$, and hence the components $q(B_i)$ are distinct and $\bigcap_{i\in I}q(B_i)=q(\bigcap_{i\in I}B_i)$ as sets. With its reduced structure this intersection is the finite quotient of $(\bigcap_{i\in I}B_i)_{\mathrm{red}}$. Indeed, on an affine quotient chart with coordinate ring $A$ upstairs, a $\Gamma$-invariant radical ideal $\mathfrak{a}$ satisfies $(A/\mathfrak{a})^\Gamma\cong A^\Gamma/(\mathfrak{a}\cap A^\Gamma)$ by exactness of invariants, and this quotient is reduced.

Each nonempty product intersection and the product compactification itself are of klt type by taking products of log resolutions, since their factors are $Z$, toric intersections, projective lines or points. Their finite quotients are of klt type by \cite[Theorem~2]{BGLM24}, and the nonempty intersections remain connected. The quotient boundary and the product boundary therefore have a common nerve, which is the join of $N(D)$ with the boundary of the $2g$-dimensional cross-polytope: a set of coordinate divisors meets precisely when it contains no opposite pair. Its realization has homotopy type $S^{6g-7}*S^{2g-1}\simeq S^{8g-7}$.

For either group denote the compactification just constructed by $(Z_G,D_G)$ and take the normalization of the graph closure of $(f_1,\ldots,f_m)$ in $Z_G\times(\mathbb{P}^1)^m$. The open variety $M_{\mathrm{B}}(X,G)$ is irreducible and $\mathbb{Q}$-factorial with symplectic singularities \cite[Theorems~1.1 and~1.3 and Section~2]{BS23}, so it is normal and klt \cite[proof of Corollary~4.3.2]{MMS22} and remains unchanged in the normalized graph.

Starting from this graph, the construction in the proof of \cite[Lemma~4.3.1]{MMS22} gives a projective $\mathbb{Q}$-factorial dlt model whose morphism to the graph is an isomorphism over the whole open variety. The boundary modifications of \cite[Lemma~4.3.3]{MMS22} then give a model $(Y_G,E_G)$ with irreducible nonempty boundary intersections, and the coordinate projections give the required extensions of the $f_j$. The composite $Y_G\to Z_G$ is projective birational, the reduced inverse image of $D_G$ is $E_G$, and both models are connected. Applying \Cref{lem:boundary-comparison} to this morphism identifies $\Delta(E_G)$ up to homotopy with the nerve computed above.
\end{proof}

\section{The Hitchin map on a neighborhood of infinity}\label{sec:angles}

In this section we denote $M_{\mathrm{B}}(X,G)$ by $M_{\mathrm{B}}$ and the Hitchin base $\mathcal{A}_G$ by $\mathcal{A}$. For $b\in\mathcal{A}\setminus\{0\}$, let $\mathrm{rad}(b)=b/\|b\|$. The radial map obtained using the positive weighted scaling of the characteristic coefficients gives the same homotopy class after identification with the unit sphere \cite[Section~4.2]{MMS22}, since each summand is multiplied by a positive real function and these multipliers can be interpolated to one.

Given $x=[\rho]\in M_{\mathrm{B}}$ and $(E,\varphi)=\Psi^{-1}(x)$, write
$$
q=\mathrm{det}\,\varphi,\qquad
t=\mathrm{tr}\,\varphi,\qquad
Q=\mathrm{det}\bigl(\varphi-\tfrac12t\,\mathrm{id}_E\bigr)
 =q-\frac{t^2}{4}.
$$
Then $\mathrm{rad}(Q,t)$ is homotopic to $\chi\circ\Psi^{-1}$ on the end, since $(q,t)\mapsto(q-r t^2/4,t)$ preserves the complement of the origin for $0\leq r\leq1$. For $G=\mathrm{SL}_2(\mathbb{C})$ we omit the trace summand of $\mathcal{A}$ and the determinant coordinates below.

For $\gamma\in\pi_1(X)$ let $h_\gamma(x)=(\mathrm{tr}\,\rho(\gamma))^2/\mathrm{det}\,\rho(\gamma)$, which is regular on $M_{\mathrm{B}}$. By the trace theorem of Procesi \cite{Pro76} and the exactness of invariants in characteristic zero, there are words $\gamma_1,\ldots,\gamma_m$ whose traces generate the coordinate ring of the special linear character variety. For the general linear group choose generators $\alpha_1,\ldots,\alpha_{2g}$ of the surface group inducing a basis of $H_1(X,\mathbb{Z})$, and let $d_i(x)=\mathrm{det}\,\rho(\alpha_i)$. The functions $h_{\gamma_j}$ and $d_i^{\pm1}$ define a finite morphism onto their affine image. Indeed, if $\eta^2=\mathrm{det}\,\rho$ and $\sigma=\eta^{-1}\rho$, then $h_{\gamma_j}=(\mathrm{tr}\,\sigma(\gamma_j))^2$ and $d_i^{\pm1}=\eta(\alpha_i)^{\pm2}$. Thus the coordinate ring of the finite cover used in the proof of \Cref{prop:boundary} is finite over the subalgebra generated by these functions, and the same holds for its intermediate invariant ring. For the special linear group the assertion follows directly by squaring the trace generators.

Let $v(x)=(\log|d_i(x)|)_{i=1}^{2g}$ in the general linear case, and let $v$ take values in the zero vector space in the special linear case. In the general linear case let $L:\mathbb{R}^{2g}\to H^0(X,K_X)$ be the inverse of the real period isomorphism $\omega\mapsto(\varepsilon\int_{\alpha_i}(\omega+\overline{\omega}))_{i=1}^{2g}$, where $\varepsilon\in\{1,-1\}$ is fixed by the convention for holonomy \cite[Section~7.4]{GX08}. The nonabelian Hodge correspondence respects tensor products and hence determinants \cite{Sim92} (see also \cite[Corollary~3.4]{HH22}). It follows that $t=L(v(x))$, and $Q$ is the quadratic coefficient of the determinant-one character $\sigma$. The latter coefficient does not depend on the square root $\eta$, since two choices differ by a unitary character of order at most two. For the special linear group $\sigma=\rho$ and $L$ denotes the map of zero vector spaces.

Let $s(x)=\max_j\log(2+|h_{\gamma_j}(x)|)$ and $S(x)=s(x)+\|v(x)\|_1$. The finiteness just proved implies that $S$ tends to infinity along every sequence leaving compact subsets of $M_{\mathrm{B}}$. In order to compare the two directions even at $Q=0$, consider the vector
$$
 u(x)=\frac{1}{S(x)}
 \left(s(x)\frac{Q}{\max\{1,\|Q\|\}},\,L(v(x))\right)\in\mathcal{A}.
$$
Its direction is homotopic on the end to $\mathrm{rad}(Q,t)$, since the two summands have only been multiplied by positive continuous functions.

For every word $\gamma$ there is a bound $\log(2+|h_\gamma|)\leq c_\gamma(1+s)$, since $\mathrm{tr}\,\sigma(\gamma)$ is a polynomial in the chosen trace generators. The graph of the coordinates
$$
 \xi_\gamma(x)=\frac{\log(2+|h_\gamma(x)|)}{S(x)},\qquad
 y(x)=\frac{v(x)}{S(x)}
$$
therefore has compact metrizable closure $K$ in the product of the one-point compactification $M_{\mathrm{B}}^+$ with countably many bounded closed intervals. The first factor retains the original topology on $M_{\mathrm{B}}$, since absolute trace values need not separate characters. Let $\partial_{\log}M_{\mathrm{B}}$ denote the fiber of $K$ over infinity, and denote the coordinate projections on $K$ by the same symbols $\xi=(\xi_\gamma)_\gamma$ and $y=(y_i)_i$.

Let $\mathcal{L}$ denote the Morgan--Shalen boundary of the special linear character variety \cite{MS84,DDW00}, with each projective log-trace vector normalized to have maximum one on the chosen trace generators. This maximum is positive before normalization because every word trace is polynomial in the generators \cite[Section~2]{DDW00}. Finally, let $S_1$ denote the unit sphere of $(\mathbb{R}^{2g},\|\cdot\|_1)$.

\begin{lem}\label[lem]{lem:joint-angle}
The boundary $\partial_{\log}M_{\mathrm{B}}$ is homeomorphic to $\mathcal{L}$ for $\mathrm{SL}_2(\mathbb{C})$ and to $\mathcal{L}*S_1$ for $\mathrm{GL}_2(\mathbb{C})$. The map $u$ extends continuously to $K$ and is nonzero on the boundary.
\end{lem}

\begin{proof}
Given $(\infty,\xi,y)\in\partial_{\log}M_{\mathrm{B}}$, let $a=\max_j\xi_{\gamma_j}$. Along every sequence converging to this point we have $s/S\to a$ and $a+\|y\|_1=1$. If $a>0$, then $s\to\infty$ and the special linear characters converge to $\ell=\xi/a$ in the Morgan--Shalen compactification, since $\log(2+|z|^2)=2\log(2+|z|)+O(1)$ and the factor two cancels on dividing by the maximum. If $a=0$, all $\xi_\gamma$ vanish by the bound above. For the special linear group $a=1$, and conversely every $\ell\in\mathcal{L}$ is attained by a sequence of special linear characters, giving the first identification.

For the general linear group each point has the form $(\xi,y)=(a\ell,(1-a)\theta)$, where $\theta\in S_1$. To realize a prescribed $0<a<1$, take special linear characters tending to $\ell$ with heights $s_j$ and tensor them with the positive scalar characters $\eta_j$ defined by $\eta_j(\alpha_i)=\exp((1-a)s_j\theta_i/(2a))$. Then $v=(1-a)s_j\theta/a$, as the determinant is $\eta_j^2$. For $a=1$ take $\eta_j=1$, and for $a=0$ keep the special linear character fixed while $v$ tends to infinity along $\theta$. The resulting parametrization descends to a continuous bijection from the compact join $\mathcal{L}*S_1$ to the Hausdorff boundary and hence is a homeomorphism.

Let $H_{\mathrm{DDW}}:\mathcal{L}\to S(H^0(X,K_X^{\otimes 2}))$ be the boundary map of Daskalopoulos, Dostoglou and Wentworth \cite[Main Theorem and Section~4]{DDW00}, identifying their unit sphere with ours by radial normalization. Their bounded quadratic coordinate is $4Q/(1+4\int_X|Q|)$, and their theorem holds also for abelian limiting length functions. When $a>0$, properness of the special linear Hitchin map gives $\|Q\|\to\infty$, and hence $Q/\|Q\|\to H_{\mathrm{DDW}}(\ell)$. When $a=0$, the first component of $u$ tends to zero since its norm is at most $s/S$, even if $Q$ has no limiting direction. The boundary value in the general linear case is therefore
$$
 \bigl(aH_{\mathrm{DDW}}(\ell),(1-a)L(\theta)\bigr),
$$
which is nonzero for every $a\in[0,1]$ and defines a continuous map on the join, with the first component zero at $a=0$ and the second component zero at $a=1$. In the special linear case the boundary value is $H_{\mathrm{DDW}}(\ell)$. Since $u$ is bounded and has these limits along every sequence approaching the boundary from $M_{\mathrm{B}}$, it extends continuously to $K$.
\end{proof}

\begin{rem}\label[rem]{rem:radial-map}
For the general linear group, the original radial Hitchin map need not extend to this logarithmic boundary. To see this, fix $0\neq\omega\in H^0(X,K_X)$ and let $\lambda_r$ be the positive character corresponding to $(\mathcal{O}_X,r\omega)$ for real $r$. If $\mu=\log|\lambda_1|$, then $\log|\lambda_r|=r\mu$ and $\mu\neq0$ by the real period isomorphism \cite[Section~7.4]{GX08}. Consider the two families of reducible characters
$$
        \rho_{R,c}=\lambda_R\otimes
             \big(\lambda_{R+c}\oplus\lambda_{R+c}^{-1}\big),
               \qquad c=0,1,\quad R\longrightarrow\infty.
$$
Both determinants have log modulus $2R\mu$. For each fixed $\gamma$, the trace of the determinant-one part is $2\cosh((R+c)\mu(\gamma))$, so that $\log(2+|h_\gamma|)=2(R+c)|\mu(\gamma)|+O(1)$. Thus the two families have the same limit in $\partial_{\log}M_{\mathrm{B}}$. Their Higgs eigenforms, however, are $(2R+c)\omega$ and $-c\omega$, so the ordinary radial Hitchin directions tend respectively to $\mathrm{rad}(0,\omega)$ and $\mathrm{rad}(-\omega^2,\omega)$. It is the homotopic representative $\mathrm{rad}(u)$ that we shall compare with boundary evaluation.
\end{rem}

\begin{prop}\label[prop]{prop:angle}
For some compactification $(Y,D)$ as in \Cref{prop:boundary} there is a map $\beta:\Delta(D)\to S(\mathcal{A})$ with $\chi\circ\Psi^{-1}\simeq\beta\circ\mathrm{ev}$ on the Betti end.
\end{prop}

\begin{proof}
By \Cref{lem:joint-angle}, $\mathrm{rad}(u)$ is continuous on a neighborhood of $\partial_{\log}M_{\mathrm{B}}$ in $K$. The coordinates $\xi_\gamma$ and $y_i$ separate points of this compact boundary, and hence the real Stone--Weierstrass theorem \cite{Sto48}, applied componentwise, gives a vector-valued real polynomial $P$ in $(\xi_\gamma)_{\gamma\in\mathcal{F}}$ and $y$ for a finite set of words $\mathcal{F}$, with uniform error less than $1/8$ on the boundary. The error is then less than $1/4$ outside a compact subset of $M_{\mathrm{B}}$.

Apply \Cref{prop:boundary} to the functions $h_{\gamma_j}$, $h_\gamma$ for $\gamma\in\mathcal{F}$ and $d_i^{\pm1}$, and denote the resulting model by $(Y,D)$. We use here only the existence of a model carrying these morphisms to $\mathbb{P}^1$ \cite[Lemmas~4.3.1 and~4.3.3]{MMS22}. Let $D_k$ be the boundary components. For each $k$, choose a positive integer $n_k$ such that $n_kD_k$ is Cartier and let $\ell_k$ be $-1/n_k$ times the logarithm of the norm of its canonical section in a continuous Hermitian metric. For each function $f$ above, let $f^*(\infty)=\sum_k b_{fk}D_k$. Then $\log(2+|f|)=\sum_k b_{fk}\ell_k+O(1)$ uniformly on $M_{\mathrm{B}}$. Indeed, on $\mathcal{O}_{\mathbb{P}^1}(\infty)$ the canonical section has norm $1/\max\{1,|z|\}$ for a continuous metric, and after passing to a common Cartier multiple the ratio of the two metrics on the same line bundle is bounded above and bounded away from zero on $Y$.

Choose component neighborhoods with nerve $\Delta(D)$ as in \cite[Lemma~4.3.4]{MMS22}. For $c$ sufficiently large each $p_k=\max\{\ell_k-c,0\}$ is supported in the corresponding neighborhood, and $T=\sum_k p_k$ tends to infinity on approaching $D$. The map $w(x)$ with barycentric coordinates $p_k(x)/T(x)$ is homotopic to $\mathrm{ev}$ on the end, since at each point its coordinates and those of the full partition defining $\mathrm{ev}$ have supports in the same simplex \cite[Section~4.2]{MMS22}. For arbitrary barycentric coordinates $w$ let $b_f(w)=\sum_k b_{fk}w_k$, so that $\log(2+|f(x)|)=T(x)b_f(w(x))+O(1)$ because each $\ell_k-p_k$ is bounded. Define
$$
 v_i(w)=b_{d_i}(w)-b_{d_i^{-1}}(w),\qquad
 B(w)=\max_j b_{h_{\gamma_j}}(w)+\sum_i|v_i(w)|.
$$

We claim that $mB(w)\geq1$ on the entire complex. At each $D_k$ at least one of the functions $h_{\gamma_j}$ or $d_i^{\pm1}$ has a pole. Otherwise all these functions would be finite at a general point of $D_k$ and bounded in a neighborhood of that point, whereas $S$ tends to infinity along a sequence approaching it from $M_{\mathrm{B}}$. Thus at each vertex the sum of their pole orders is at least one. Moreover, the pole divisors of $d_i$ and $d_i^{-1}$ are disjoint since they lie in distinct fibers of the morphism $d_i:Y\to\mathbb{P}^1$. On each simplex we consequently have $|v_i(w)|=b_{d_i}(w)+b_{d_i^{-1}}(w)$. Averaging the vertex inequalities with weights $w_k$ and using $\sum_j b_{h_{\gamma_j}}(w)\leq m\max_j b_{h_{\gamma_j}}(w)$ proves the claim, also in the absence of determinant coordinates.

The estimate for the functions and the identity $\log|d_i|=\log(2+|d_i|)-\log(2+|d_i|^{-1})+O(1)$ now give $S(x)=T(x) B(w(x))+O(1)$. For $w\in\Delta(D)$ define
$$
 H(w)=P\left(\left(\frac{b_{h_\gamma}(w)}{B(w)}\right)_{\gamma\in\mathcal{F}},
                 \left(\frac{v_i(w)}{B(w)}\right)_i\right).
$$
Since $B\geq 1/m$, the arguments of $P$ at $w(x)$ differ from the normalized coordinates of $x$ by $O(1/T(x))$ uniformly on the end. These arguments stay in a compact set, so the approximation by $P$ gives $\|H(w(x))-\mathrm{rad}(u(x))\|<1/2$ outside a compact set.

It remains to verify that $H$ has no zero anywhere on $\Delta(D)$. Given a point $w$ in the relative interior of a face, we choose a simple normal crossings point of the corresponding stratum outside all other components, which is possible since $(Y,D)$ is dlt. If $z_k$ are the normal coordinates cutting out the incident components, take $z_k=\exp(-R w_k)$ and keep the other coordinates fixed as $R\to\infty$. Along this path $\ell_k=Rw_k+O(1)$ for the incident components and the other $\ell_k$ remain bounded, hence $w(x)\to w$. Every point belongs to the relative interior of its smallest face, so the preceding estimate gives $\|H(w)\|\geq1/2$ everywhere. Then $\beta=\mathrm{rad}\circ H$ is defined on all of $\Delta(D)$, and radial projection of the segment from $H(w(x))$ to $\mathrm{rad}(u(x))$ gives the required homotopy, since $w\simeq\mathrm{ev}$ on the end.
\end{proof}

\begin{proof}[Proof of Theorem~\ref{thm:main}]
For $R>0$ let $U_{\mathrm{Dol}}(R)=\{\|h_G\|>R\}$, and on the Betti side let $U_{\mathrm{B}}(\epsilon)=\{0<b<\epsilon\}$, where $b:Y\to\mathbb{R}_{\geq0}$ is a continuous semialgebraic function with $b^{-1}(0)=D$ and $\epsilon>0$ is small enough that $U_{\mathrm{B}}(\epsilon)$ lies in the domain of the chosen evaluation \cite[Section~4.2]{MMS22}. By properness of $h_G$ and compactness of $Y$, both families are cofinal among neighborhoods of infinity, and within each family all inclusions sufficiently far out are homotopy equivalences by semialgebraic triviality \cite{Har80}. Let $A_R=\Psi(U_{\mathrm{Dol}}(R))$ and $B_\epsilon=U_{\mathrm{B}}(\epsilon)$. Choose successively $\epsilon,R,\epsilon',R'$ so that $A_{R'}\subset B_{\epsilon'}\subset A_R\subset B_\epsilon$ and the two inclusions within each family are equivalences. Then $B_{\epsilon'}\to A_R$ has a right inverse in the homotopy category by the equivalence $A_{R'}\to A_R$ and a left inverse by the equivalence $B_{\epsilon'}\to B_\epsilon$. It follows that $A_R\to B_\epsilon$ is an equivalence as well, which gives the top arrow without requiring $\Psi$ to be semialgebraic \cite[Lemma~A.0.1]{MMS22}.

For the compactification and map $\beta$ of \Cref{prop:angle}, we obtain a right inverse up to homotopy from a Hitchin section \cite{Hit87}.

Choose a line bundle $\kappa$ together with an isomorphism $\kappa^{\otimes 2}\cong K_X$, and for a point of $\mathcal{A}_G$, which we write as $(q,t)$ with $t=0$ in the special linear case, consider the Higgs bundle
$$
 E=\kappa\oplus\kappa^{-1},\qquad
 \varphi_{q,t}=\begin{pmatrix}0&-q\\1&t\end{pmatrix},
$$
whose Higgs field has determinant $q$ and trace $t$. These Higgs bundles are stable: any line subbundle of nonnegative degree has zero projection to $\kappa^{-1}$ since $\mathrm{deg}(\kappa^{-1})=1-g<0$, and no subline of $\kappa$ can be invariant since the lower left entry induces an isomorphism $\kappa\to\kappa^{-1}\otimes K_X$.

Let $\sigma_R:S(\mathcal{A}_G)\to M_{\mathrm{Dol}}(X,G)$ be the restriction of this section to the sphere of radius $R$, parametrized by unit vectors. Choose $R_0$ so large that $U_{\mathrm{Dol}}(R_0)$ lies in the chosen Dolbeault end and its image under $\Psi$ lies in the domain of the homotopy in \Cref{prop:angle}. Then for every $R>R_0$ the section sphere lies in $U_{\mathrm{Dol}}(R_0)$. We therefore have $\chi\circ\sigma_R=\mathrm{id}$ and $\beta\circ\mathrm{ev}\circ\Psi\circ\sigma_R\simeq\mathrm{id}_{S(\mathcal{A}_G)}$. By \Cref{prop:boundary}, $\Delta(D)$ has the homotopy type of a sphere of the same dimension as $S(\mathcal{A}_G)$. After choosing a homotopy equivalence with this sphere, the degrees of $\beta$ and $\mathrm{ev}\circ\Psi\circ\sigma_R$ are integers whose product is one. By the degree classification of sphere maps \cite[Corollary~4.25]{Hat02}, $\beta$ is a homotopy equivalence with homotopy inverse $a_G=\mathrm{ev}\circ\Psi\circ\sigma_R$. Composing the homotopy of \Cref{prop:angle} with $a_G$ gives $a_G\circ\chi\simeq\mathrm{ev}\circ\Psi$.

For another projective reduced dlt model satisfying \cite[Assumption~4.2.4]{MMS22}, take the normalization of the graph of the identity between the two compactifications and a common dlt model over it, as in the last paragraph of \Cref{prop:boundary}. Both projections restrict to the identity on $M_{\mathrm{B}}(X,G)$. By \Cref{lem:boundary-comparison} they give homotopy equivalences of dual complexes which intertwine the evaluations on a common end. Composing one with a homotopy inverse of the other therefore transports the diagram just proved to the prescribed model, including the prescribed full evaluation. This also recovers in this setting the independence discussed in \cite[Appendix~A]{MMS22}.

Finally, if another map $a'_G$ satisfies the same comparison on an end, restriction to a sufficiently distant section sphere gives $a'_G\simeq\mathrm{ev}\circ\Psi\circ\sigma_R\simeq a_G$. In particular, for fixed evaluation the choice of the square root of $K_X$ has no effect on the resulting homotopy class.
\end{proof}

\begin{rem}\label[rem]{rem:fixed-determinant}
We compare the two evaluations associated with a fixed determinant. Let $M_{\mathrm{B}}^\delta$ be the fiber of the determinant map on $M_{\mathrm{B}}(X,\mathrm{GL}_2(\mathbb{C}))$ over a character $\delta:\pi_1(X)\to\mathbb{C}^*$. Since $H_1(X,\mathbb{Z})$ is free, $\delta$ has a square root $\eta$, and tensoring by $\eta$ identifies $M_{\mathrm{B}}(X,\mathrm{SL}_2(\mathbb{C}))$ with $M_{\mathrm{B}}^\delta$. On the Dolbeault side this is tensoring by the corresponding harmonic line bundle \cite{Sim92,GX08}, which fixes the trace-free coefficient $Q$ and gives the trace the constant value $t_\delta=L((\log|\delta(\alpha_i)|)_{i=1}^{2g})$. With its own dlt compactification and boundary evaluation, the fiber therefore has the special linear comparison with $S^{6g-7}$.

If instead we restrict the general linear evaluation to this fiber, its target is still the dual complex for the full general linear character variety. On the fiber the characteristic coefficients are $(Q+t_\delta^2/4,t_\delta)$, and on a sufficiently small neighborhood of infinity the straight segment to $(Q,0)$ avoids the origin since $\|Q\|\to\infty$. The restricted radial map is thus homotopic to the intrinsic radial map followed by the equatorial inclusion $S^{6g-7}\hookrightarrow S^{8g-7}$. This inclusion is nullhomotopic, and hence by \Cref{thm:main} the general linear evaluation restricted to the fiber is nullhomotopic as well.
\end{rem}

\medskip


\noindent \textbf{Declaration of generative AI and AI-assisted technologies.} During the preparation of this work, the authors used OpenAI's ChatGPT (versions 5.6 and 6 Plus) to explore proof strategies and improve the exposition. The authors critically reviewed and edited all AI-assisted output, independently verified
all mathematical statements and proofs, and takes full responsibility for the content of the article.

\end{document}